\documentclass[12pt,reqno,a4paper]{amsart}
\usepackage[T1]{fontenc}
\usepackage{lmodern}
\usepackage{amsmath,amssymb,amsthm,mathtools}
\usepackage{microtype}
\usepackage{needspace}
\usepackage[margin=3cm]{geometry}
\usepackage{xcolor}
\usepackage{hyperref}
\hypersetup{pdftitle={Polynomiality of Fractional-Part Jordan Sums},pdfauthor={Diego Chicharro Gordo},pdfsubject={Jordan totient functions, fractional parts, natural boundaries, multiplicative functions},pdfkeywords={Jordan totient functions, fractional parts, natural boundaries, multiplicative functions},colorlinks=true,linkcolor=blue!45!black,citecolor=blue!45!black,urlcolor=blue!45!black}

\numberwithin{equation}{section}
\newtheorem{theorem}{Theorem}[section]
\theoremstyle{remark}
\newtheorem*{remark}{Remark}

\newcommand{\CC}{\mathbb C}
\newcommand{\QQ}{\mathbb Q}
\newcommand{\ZZ}{\mathbb Z}
\newcommand{\NN}{\mathbb N}
\newcommand{\floor}[1]{\left\lfloor #1\right\rfloor}
\newcommand{\ceil}[1]{\left\lceil #1\right\rceil}
\DeclareMathOperator{\den}{den}
\DeclareMathOperator{\id}{id}
\title{Polynomiality of Fractional-Part Jordan Sums}
\author{Diego Chicharro Gordo}
\address{Department of Mathematics, King's College London, London, WC2R 2LS, UK}
\email{diego.chicharro@kcl.ac.uk}
\date{10 November 2025}

\begin{document}

\begin{abstract}
We study $F_{B,f}(n)=\sum_{m\geq1}f(m)B(\{n/m\})$, where $B$ is a right-continuous step function with finitely many jumps, vanishing near zero. For each integer $r\geq1$, we prove that $F_{B,J_r}(n)$ is a polynomial in $n$ if and only if $B$ is a finite linear combination of the functions $\lfloor qx\rfloor$, $q\geq2$. In all other cases the generating function of $F_{B,J_r}$ has the unit circle as a natural boundary. Conversely, among multiplicative functions with $f(1)=1$, polynomiality for $B(x)=\lfloor2x\rfloor$ and $B(x)=\lfloor3x\rfloor$ characterises the Jordan totient functions $J_r$, $r\geq0$, and the M\"obius function.
\end{abstract}

\maketitle

\section{Introduction}

For every positive integer $n$, Euler's totient function satisfies
\begin{equation}\label{eq:half}
 \sum_{\substack{m\geq1\\\{n/m\}\geq1/2}}\varphi(m)=n^2,
\end{equation}
where $\{x\}=x-\lfloor x\rfloor$ denotes the fractional part of $x$. This identity follows from the classical divisor sum $\sum_{d\mid k}\varphi(d)=k$, which upon summation over $k\leq n$ gives
\[
 \sum_{m\geq1}\varphi(m)\floor{\frac nm}=\frac{n(n+1)}2.
\]
Replacing $n$ by $2n$ and subtracting twice the original identity gives \eqref{eq:half}, since $\lfloor2x\rfloor-2\lfloor x\rfloor=\lfloor2\{x\}\rfloor$. The same argument gives, for every positive integer $M$,
\begin{equation}\label{eq:intervals}
 \sum_{\substack{m\geq1\\\{n/m\}\in I_M}}\varphi(m)=Mn^2,
 \qquad I_M=\bigcup_{j=1}^M\left[\frac{j}{M+1},\frac jM\right),
\end{equation}
since the indicator of $I_M$ on $[0,1)$ is $\lfloor(M+1)x\rfloor-\lfloor Mx\rfloor$.

To determine when identities of this type hold, we consider
\begin{equation}\label{eq:F}
 F_{B,f}(n)=\sum_{m\geq1}f(m)B\left(\left\{\frac nm\right\}\right),
\end{equation}
where $f$ is an arithmetic function and $B:[0,1)\to\CC$ is a right-continuous step function with finitely many jumps, vanishing near zero so that the sum is finite.

Our first result characterises the functions $B$ for which \eqref{eq:F} is polynomial in $n$ when $f$ is a Jordan totient function $J_r$ of positive integral order. We prove that this occurs precisely when $B$ is a finite linear combination of the functions $\lfloor qx\rfloor$ with $q\geq2$. Equivalently, all jumps of the periodic extension of $B$ must occur at rational points, and the jump at a reduced fraction $b/q$ must depend only on $q$. In particular, among the intervals $[u,v)$ with $0<u<v\leq1$, the interval $[1/2,1)$ in \eqref{eq:half} is the only one for which the corresponding sum is polynomial.

The necessity of the jump condition follows from a stronger result: if the condition fails, the unit circle is a natural boundary of
\[
 \sum_{n\geq1}F_{B,J_r}(n)z^n.
\]

We then consider the converse problem, in which the arithmetic function is allowed to vary. We show that the only multiplicative functions $f$ for which both $F_{B_2,f}$ and $F_{B_3,f}$ are polynomials, where $B_q(x)=\lfloor qx\rfloor$, are the M\"obius function and the Jordan totient functions $J_r$ of nonnegative integral order. For each fixed prime $p$, polynomiality for all $B_{p^a}$, $a\geq1$, does not suffice for this characterisation, even for positive multiplicative functions. If the polynomial is prescribed, one test suffices: we prove that \eqref{eq:half} characterises $\varphi$ among multiplicative functions, and establish the analogous result for every $J_r$ with $r\geq1$.

In the case where $B$ is an indicator function, the first result connects \eqref{eq:F} with a classification problem studied by Vasyunin \cite{Vasyunin} in connection with the Nyman--Beurling formulation of the Riemann hypothesis. We show in Section~\ref{sec:floor} that every nonzero indicator function giving a polynomial in \eqref{eq:F} for some $J_r$, $r\geq1$, arises from an integral factorial ratio with one more factorial in the denominator than in the numerator. Such ratios were classified by Bober \cite{Bober}, proving the conjectures of Vasyunin; see also Soundararajan \cite{Soundararajan} for an alternative proof. Consequently, Bober's three families and 52 sporadic tuples describe, up to dilation, all unions of intervals giving identities of the form $c n^2$. For $f=\varphi$, the polynomials also admit an interpretation as degrees of the corresponding $q$-factorial ratios.

The proof of the first theorem is based on radial limits of the generating function of the first differences of \eqref{eq:F}. We treat rational and irrational jumps separately, using roots of unity of prime order in the former case and the squarefree support of the M\"obius function in the latter. Natural boundaries for power series associated with irrational rotations were studied by Breuer and Simon \cite{BS}, extending a classical example of Hecke \cite{Hecke}. The main difficulty is to exclude cancellation among infinitely many weighted contributions. The proofs of the remaining two theorems use elementary properties of multiplicative functions.

\section{Main results}

Throughout, polynomiality of a function of $n$ means agreement with a polynomial for every integer $n\geq1$.

Write $\mu$ for the M\"obius function and $*$ for Dirichlet convolution. Put
\[
 J_r=\mu*\id_r,\qquad \id_r(n)=n^r,\qquad P_r(n)=\sum_{k=1}^n k^r\qquad(r\in\ZZ_{\geq0}).
\]
Thus $P_r$ is a polynomial, $J_1=\varphi$ and $J_0$ is the indicator of $\{1\}$.

Let $B:[0,1)\to\CC$ be as in \eqref{eq:F}. We write $a_t=B(t)-B(t^-)$ for $0<t<1$, where $B(t^-)$ is the left limit, and $a_1=-B(1^-)$. These are the jumps of the periodic extension of $B$, so $\sum_{0<t\leq1}a_t=0$ because $B(0)=0$. Let $E$ denote the complex vector space of such $B$ with $a_t=0$ for irrational $t$ and
\begin{equation}
 a_{b/q}=c_q\qquad(1\leq b\leq q,\ (b,q)=1)
\end{equation}
for some complex constants $c_q$, only finitely many of which are nonzero; here $(b,q)=\gcd(b,q)$, and the constants $c_q$ are allowed to be zero. If all jumps lie on a rational grid of denominator $N$, the point $j/N$ ($1\leq j\leq N$) has reduced denominator $N/(j,N)$, so this means that the jump at $j/N$ depends only on $(j,N)$; in the terminology of arithmetic functions, the function $j\mapsto a_{j/N}$ is $N$-even \cite[\S2.3]{TH}. Put $B_q(x)=\lfloor qx\rfloor$ for $0\leq x<1$.

\begin{theorem}\label{thm:B}
Let $r\geq1$ be an integer. The following are equivalent.
\begin{enumerate}
\item[(i)] $F_{B,J_r}(n)$ is a polynomial in $n$.
\item[(ii)] $B$ is a finite linear combination of the functions $B_q$, $q\geq2$.
\item[(iii)] $B\in E$.
\end{enumerate}
If these conditions hold, then
\begin{equation}\label{eq:poly}
 F_{B,J_r}(n)=\sum_{q\geq1}c_q\sum_{d\mid q}\mu(d)P_r(qn/d).
\end{equation}
If they fail, the unit circle is a natural boundary of $\sum_{n\geq1}F_{B,J_r}(n)z^n$.
\end{theorem}

The sum in \eqref{eq:poly} is finite. Since $B$ vanishes near zero, there is a constant $C_B$ such that only $m\leq C_B n$ occur in \eqref{eq:F}, and $0<J_r(m)\leq m^r$ gives $F_{B,J_r}(n)=O_{B,r}(n^{r+1})$. Thus the series converges for $|z|<1$. For this family of generating functions, Theorem~\ref{thm:B} shows that rationality is equivalent to eventual polynomiality of $F_{B,J_r}$; in that case \eqref{eq:poly} gives a polynomial formula valid for every $n\geq1$. The class of step functions for which the sum is polynomial is independent of $r\geq1$. The restriction $r\ge1$ is essential: since $J_0$ is supported at $1$ and $B(0)=0$, one has $F_{B,J_0}(n)=0$ for every admissible~$B$.

For the converse problem we take multiplicative functions to satisfy $f(1)=1$.

\Needspace{8\baselineskip}
\begin{theorem}\label{thm:f}
Let $f:\NN\to\CC$ be multiplicative. The following are equivalent.
\begin{enumerate}
\item[(i)] $F_{B,f}(n)$ is a polynomial in $n$ for every $B\in E$.
\item[(ii)] $F_{B_2,f}(n)$ and $F_{B_3,f}(n)$ are polynomials in $n$.
\item[(iii)] $f=\mu$ or $f=J_r$ for some integer $r\geq0$.
\end{enumerate}
For any fixed prime $p$, polynomiality of $F_{B_{p^a},f}$ for every $a\geq1$ does not imply \textup{(iii)}, even if $f$ is positive.
\end{theorem}

For the functions in \textup{(iii)} we have
\begin{equation}\label{eq:tests}
 F_{B_q,J_r}(n)=P_r(qn)-qP_r(n),\qquad F_{B_q,\mu}(n)=1-q.
\end{equation}
For $r=0$ the sum vanishes since $J_0$ is supported at $1$. The following result shows that a single prescribed identity suffices to determine $J_r$ when $r\geq1$.

\Needspace{6\baselineskip}
\begin{theorem}\label{thm:one}
Let $f:\NN\to\CC$ be multiplicative with $f(1)=1$ and let $r\geq1$ be an integer. Then
\[
 \sum_{\substack{m\geq1\\\{n/m\}\geq1/2}}f(m)=P_r(2n)-2P_r(n)\qquad(n\geq1)
\]
if and only if $f=J_r$.
\end{theorem}

For $r=1$ the right-hand side is $n^2$, giving the converse of \eqref{eq:half}.

The periodic extension of the indicator of $[u,v)$, $0<u<v\leq1$, has one positive and one negative jump. If the indicator belongs to $E$, all reduced fractions of a given denominator must carry the same jump. Thus the reduced denominator $q$ of either endpoint satisfies $\varphi(q)=1$, so $q\in\{1,2\}$. It follows that $[u,v)=[1/2,1)$.

\section{Floor functions and divisor sums}\label{sec:floor}

Write $g=f*1$, where $1$ denotes the constant function, and put
\[
 S(n)=\sum_{k=1}^n g(k)=\sum_{m\geq1}f(m)\floor{\frac nm}.
\]
Since $B_q(\{x\})=\lfloor qx\rfloor-q\lfloor x\rfloor$, we obtain
\begin{equation}\label{eq:dilate}
 F_{B_q,f}(n)=S(qn)-qS(n).
\end{equation}
This proves \eqref{eq:tests}, since $J_r*1=\id_r$ and $\mu*1=J_0$. More generally, for positive integers $a,b$,
\begin{equation}\label{eq:dilation}
 F_{B_{ab},f}(n)=F_{B_a,f}(bn)+aF_{B_b,f}(n)
                =F_{B_b,f}(an)+bF_{B_a,f}(n).
\end{equation}
In particular, polynomiality of the pair $\{F_{B_a,f},F_{B_b,f}\}$ is equivalent to that of either $\{F_{B_a,f},F_{B_{ab},f}\}$ or $\{F_{B_b,f},F_{B_{ab},f}\}$; thus the pair $(2,3)$ in Theorem~\ref{thm:f} may equivalently be replaced by $(2,6)$ or $(3,6)$.

To recover $B$ from its jumps, let $C_q(x)$ count the reduced fractions in $(0,x]$ with denominator $q$. In particular $C_1=0$ on $[0,1)$. Grouping $1/q,\ldots,(q-1)/q$ by reduced denominator gives
\[
 B_q=\sum_{d\mid q}C_d,\qquad C_q=\sum_{d\mid q}\mu(d)B_{q/d}.
\]
Since $B=\sum_q c_qC_q$ for $B\in E$, it is a finite linear combination of the $B_q$. Conversely, at a reduced fraction $b/d$ in $(0,1)$, the jump of $B_q$ is $1$ if $d\mid q$ and $0$ otherwise, so every such linear combination belongs to $E$. This proves the equivalence of \textup{(ii)} and \textup{(iii)} in Theorem~\ref{thm:B}. Together with \eqref{eq:tests}, it also proves \textup{(ii)}$\Rightarrow$\textup{(i)} in Theorem~\ref{thm:B} and \textup{(iii)}$\Rightarrow$\textup{(i)} in Theorem~\ref{thm:f}. Moreover,
\[
 F_{C_q,J_r}(n)=\sum_{d\mid q}\mu(d)P_r(qn/d)-\varphi(q)P_r(n).
\]
On multiplying by $c_q$ and summing, the last terms cancel since $\sum_{q\ge1} c_q\varphi(q)=0$ is the sum of all cyclic jumps, with $q=1$ included, $\varphi(1)=1$, $C_1=0$ and $c_1=a_1$. This gives \eqref{eq:poly}.

\subsection*{Unions of intervals}
Let $B$ be the indicator of a nonempty finite union of intervals $[u,v)$ with $0<u<v\leq1$. Suppose that $F_{B,J_r}$ is polynomial for some $r\geq1$. By Theorem~\ref{thm:B} we have $B\in E$, and the expansion above has integral coefficients since the jumps are integers. On $[0,1)$ write $B=\sum_{q\geq2}d_qB_q$ with $d_q\in\ZZ$. Then
\[
 \sum_{q\geq2}d_q\lfloor qx\rfloor=B(\{x\})+\Bigl(\sum_{q\geq2}qd_q\Bigr)\lfloor x\rfloor,
\]
so rearranging and separating the positive and negative coefficients, including that of $\lfloor x\rfloor$, gives
\begin{equation}\label{eq:balance}
 B(\{x\})=\sum_{i=1}^K\lfloor \alpha_i x\rfloor-\sum_{j=1}^L\lfloor \beta_j x\rfloor,
 \qquad \sum_i \alpha_i=\sum_j \beta_j
\end{equation}
with positive integers $\alpha_i,\beta_j$. For $0<x<1$ such that none of the numbers $\alpha_i x,\beta_j x$ is an integer, we have $\lfloor ax\rfloor+\lfloor a(1-x)\rfloor=a-1$ for every entry $a$. Thus, away from this finite exceptional set,
\[
 B(x)+B(1-x)=L-K.
\]
Indeed, at a point outside the exceptional set with $B(x)=1$, $L-K=B(x)+B(1-x)\geq1$, while for small generic $x$ we have $B(x)=0$ and hence $L-K\leq1$. Thus $L=K+1$.

Put $A_n=\prod_i(\alpha_i n)!/\prod_j(\beta_j n)!$. By Legendre's formula, for every prime $p$,
\[
 v_p(A_n)=\sum_{\nu\geq1}B(\{n/p^\nu\})\geq0.
\]
Thus $A_n$ is an integer. Conversely, given two tuples of equal sum with $L=K+1$, suppose every $A_n$ is an integer. If the floor sum in \eqref{eq:balance} is negative somewhere, it is negative on an interval in $(0,1)$ by periodicity and right continuity. Choose a prime $p$ sufficiently large that it exceeds every entry and that $n/p$ lies in this interval for some integer $n$. Then $n/p^2<1/p$, so all terms after the first vanish and $v_p(A_n)<0$, a contradiction. This is Landau's criterion in the present setting (see \cite[Corollary~2.2]{BellBober}). By the reflection identity (see also \cite[Lemma~2.3]{BellBober}), we have $B(x)+B(1-x)=1$ away from the finite exceptional set; since the floor sum is integer-valued and nonnegative, and right continuity extends the conclusion to the endpoints, it takes only the values $0$ and $1$.

Cancel common entries and divide the remaining entries by their greatest common divisor $d$; this is Bober's gcd normalisation, and it writes $B(x)=B_0(\{dx\})$ for the resulting primitive indicator $B_0$. Since $B_0(y)=B(y/d)$ for $0\leq y<1$, it again takes only the values $0$ and $1$, so Legendre's formula applied to the primitive tuple gives integrality for every $n$. After cancellation no numerator entry equals a denominator entry, and the divided entries have greatest common divisor $1$; these are precisely Bober's hypotheses. Bober \cite[Tables~1 and~2]{Bober} gives three families, with $a,b$ coprime positive integers, and $52$ sporadic cases; see also \cite[Theorem~1.1]{Soundararajan}. For the original tuples, linearity from \eqref{eq:tests} and the equal-sum condition gives
\[
 F_{B,\varphi}(n)=\frac{n^2}2\left(\sum_i \alpha_i^2-\sum_j \beta_j^2\right).
\]
More generally, for every integer $s\ge1$, the equal-sum condition gives
\[
 F_{B,J_s}(n)=\sum_i P_s(\alpha_i n)-\sum_j P_s(\beta_j n).
\]
The three families and Chebyshev's example are given below; the displayed tuples are reduced, with $\gcd(a,b)=1$. In the second row $a>b$ ensures positivity of $a-b$; the other exclusions in the second and third rows are precisely the common-entry cases:
\[
 \begin{array}{ccc}
 \hline
 (\alpha_i/d)&(\beta_j/d)&F_{B_0,\varphi}(n)/n^2\\
 \hline
 (a+b)&(a,b)&ab\\
 (2a,b)&(a,2b,a-b)\quad(a>b,\ a\ne2b)&(a-b)(a+2b)\\
 (2a,2b)&(a,b,a+b)\quad((a,b)\notin\{(1,1),(1,2),(2,1)\})&a^2-ab+b^2\\
 \hline
 (30,1)&(15,10,6)&270\\
 \hline
 \end{array}
\]
The first row with $a=M$, $b=1$ gives \eqref{eq:intervals}. The last is Chebyshev's factorial ratio $(30n)!n!/((15n)!(10n)!(6n)!)$ and gives $270n^2$ for the indicator $\lfloor30x\rfloor-\lfloor15x\rfloor-\lfloor10x\rfloor-\lfloor6x\rfloor$ on $[0,1)$ (the periodic version includes $+\lfloor x\rfloor$). The identities for the original tuples are obtained by replacing $n$ by $dn$.

\begin{remark}
There is also a direct interpretation of these sums as degrees. Replace $k!$ in $A_n$ by $[k]_z!=\prod_{j=1}^k\frac{1-z^j}{1-z}$. The exponent of the $m$th cyclotomic polynomial $\Phi_m(z)$ in $[k]_z!$ is $\lfloor k/m\rfloor$ for $m\geq2$, since $\Phi_m(z)$ divides $1-z^j$ precisely when $m\mid j$ \cite{WZ}. Thus
\[
 \frac{\prod_i[\alpha_i n]_z!}{\prod_j[\beta_j n]_z!}
 =\prod_{\substack{m\geq2\\B(\{n/m\})=1}}\Phi_m(z).
\]
The degree on the right is $F_{B,\varphi}(n)$ since $\deg\Phi_m=\varphi(m)$. On the left, $\deg [k]_z!=\binom k2$ and the linear terms cancel by \eqref{eq:balance}. Thus \eqref{eq:half} gives the degree of the central Gaussian binomial coefficient $[2n]_z!/[n]_z!^2$.
\end{remark}

\subsection*{Counterexamples}
Fix a prime $p$ and put
\[
 g(n)=n(1+\lambda v_p(n)),\qquad f=\mu*g,\qquad \lambda>0.
\]
At most one of two coprime integers is divisible by $p$, so $g$ and $f$ are multiplicative. Also $f(\ell^a)=g(\ell^a)-g(\ell^{a-1})>0$ for every prime $\ell$ and $a\ge1$, since $g$ is strictly increasing on the prime powers. For every prime $\ell\ne p$ we have $g(\ell)=\ell$, whereas $g(p)\ne p$, excluding \textup{(iii)}. In $S(pn)$ only multiples of $p$ contribute to the term in $\lambda$. Since $v_p(pm)=1+v_p(m)$, \eqref{eq:dilate} gives
\[
 F_{B_p,f}(n)=P_1(pn)-pP_1(n)+\lambda pP_1(n).
\]
More generally, for $\lambda>0$ the dilation identity \eqref{eq:dilation} and induction show that $F_{B_{p^a},f}$ is polynomial for every $a\ge1$. Thus no collection of tests at powers of one fixed prime suffices, even under positivity. The multiplicativity hypothesis is also necessary, even for positive integer-valued functions: the function $f=2\varphi-J_0$ satisfies $f(1)=1$, $f(n)=2\varphi(n)>0$ for $n>1$, and $f(2)f(3)=8\ne4=f(6)$. Since $J_0*1=1$ and $\varphi*1=\id_1$, we have $f*1=2\id_1-1$, so $S(n)=n^2$ and
\[
F_{B_q,f}(n)=S(qn)-qS(n)=q(q-1)n^2\qquad(q\ge1).
\]
Hence $F_{B,f}$ is polynomial for every $B\in E$, although $f$ is neither $\mu$ nor any $J_r$.

Eventual polynomiality does not suffice in Theorem~\ref{thm:f}. Indeed, let $g(1)=1$, $g(2)=2$ and $g(n)=0$ for $n\geq3$. Then $g$ and $f=\mu*g$ are multiplicative, and $S(1)=1$, $S(n)=3$ for $n\geq2$. By \eqref{eq:dilate}, for $q\geq2$ we have
\[
 F_{B_q,f}(n)=\begin{cases}3-q,&n=1,\\3(1-q),&n\geq2.\end{cases}
\]
Yet $f(2)=1$ and $f(3)=-1$, so $f$ is neither $\mu$ nor any $J_r$.

The restriction $r\geq1$ in Theorem~\ref{thm:one} is also necessary. Take $g(1)=1$, $g(2^i)=2^{i-1}$ for $i\geq1$ and $g(n)=0$ otherwise. Then $g$ is multiplicative and $S(n)$ is the largest power of $2$ at most $n$. Thus $S(2n)=2S(n)$, and $f=\mu*g$ gives the same zero sum as $J_0$ although $f\ne J_0$. Conversely, nonnegativity alone forces the exceptional $r=0$ identity for every $q\ge2$: if $f\ge0$, $f(1)=1$ and $F_{B_q,f}\equiv0$, then for any $m>1$ taking $n=\lceil m/q\rceil$ gives $1\le n<m$ and $B_q(\{n/m\})=B_q(n/m)\ge1$, so the nonnegative sum contains the term $f(m)$ and forces $f(m)=0$. Hence $f=J_0$.

\section{Proof of Theorem~\ref{thm:B}}

It remains to prove that the unit circle is a natural boundary whenever $B\notin E$. We first derive a formula for suitable radial limits, valid for arbitrary real jump locations, and then treat rational and irrational jumps separately.

\subsection{Radial limits}\label{subsec:radial}

Write $\sigma=r+1$, $e(x)=e^{2\pi ix}$ and
\[
 U=\{k+t:k\in\ZZ_{\geq0},\ 0<t\leq1,\ a_t\ne0\},\qquad a(k+t)=a_t.
\]
Since the cyclic jumps sum to zero, $B(\{x\})=\sum_{u\in U,\,u\leq x}a(u)$ for $x\geq0$. For each $m\geq1$, a jump at $u$ contributes to the first difference at $n$ precisely when $n-1<m u\leq n$. Thus
\begin{equation}\label{eq:diff}
 D(z):=(1-z)\sum_{n\geq1}F_{B,J_r}(n)z^n
 =\sum_{u\in U}\sum_{d,l\geq1}a(u)\mu(d)l^r z^{\ceil{dul}},
\end{equation}
where we used $J_r=\mu*\id_r$. The sums are absolutely convergent for $|z|<1$, since $U$ is a finite union of progressions bounded away from zero and the coefficients $a(u)$ are bounded.

If $v>0$ is irrational, then for every integer $n\geq1$ the coefficient of $z^n$ in $\sum_{l\geq1}z^{\ceil{vl}}$ is
\[
 \floor{\frac n v}-\floor{\frac{n-1}v}
 =\floor{\frac1v}+\mathbf{1}_{[1-\{1/v\},1)}\left(\left\{\frac{n-1}v\right\}\right).
\]
The generating function of this sequence has a natural boundary by Breuer and Simon \cite[Theorem~7.1]{BS}. In \eqref{eq:diff}, even one irrational jump gives infinitely many slopes $v=du$.

For real $\theta$ and $v>0$, put
\[
 M(v,\theta)=\lim_{X\to\infty}\frac1X\sum_{l\leq X}e(\theta\ceil{vl}).
\]
For rational $v=b/c$ in lowest terms, splitting $l$ into residue classes modulo $c$ gives a geometric progression of ratio $e(b\theta)$ in each class. Hence
\[
 M(b/c,\theta)=0 \quad\text{if }e(b\theta)\ne1,
\]
and in particular it vanishes for irrational $\theta$. If $e(b\theta)=1$, then
\[
 M(b/c,\theta)=\frac1c\sum_{h=1}^{c}e\bigl(\theta\ceil{bh/c}\bigr).
\]
For irrational $v$ we have
\begin{equation}\label{eq:mean}
 M(v,\theta)=
 \begin{cases}
 \displaystyle\int_0^1 e(\theta(1-x)+jx)\,dx,&v(\theta-j)\in\ZZ\text{ for some }j\in\ZZ,\\
 0,&\text{otherwise}.
 \end{cases}
\end{equation}
Indeed, $e(\theta\ceil{vl})=e(\theta vl)e(\theta(1-\{vl\}))$. Approximate $e(\theta(1-x))$ on $(0,1)$ in $L^1$ by trigonometric polynomials. The absolute error is Riemann integrable, so by equidistribution of $\{vl\}$ its mean equals its integral. Only a mode $e(-jx)$ with $v(\theta-j)\in\ZZ$ survives averaging, and there is at most one such $j$. Its Fourier coefficient is the integral in \eqref{eq:mean}.

We claim that
\begin{equation}\label{eq:limit}
 L(\theta):=\lim_{\varepsilon\to0^+}\frac{\varepsilon^\sigma}{r!}D(e(\theta)e^{-\varepsilon})
 =\sum_{u\in U}\sum_{d\geq1}\frac{a(u)\mu(d)}{(du)^\sigma}M(du,\theta).
\end{equation}
For $y>0$ we have $y^\sigma\sum_{l\geq1}l^re^{-yl}\ll_r1$, by bounding $(yl)^re^{-yl/2}$ and summing a geometric series. Taking $y=\varepsilon du$ bounds the normalised inner sum in \eqref{eq:diff} absolutely by $O_r((du)^{-\sigma})$, uniformly in $\theta$; this is summable over $d,u$ since $\sigma\geq2$ and $U$ is a finite union of progressions. Moreover, since $0\le\ceil{dul}-dul<1$,
\[
 |e^{-\varepsilon\ceil{dul}}-e^{-\varepsilon dul}|
 \le \varepsilon e^{-\varepsilon dul}.
\]
After multiplication by $\varepsilon^\sigma/r!$ and summation in $l$, the total replacement error is therefore bounded by
\[
 \varepsilon\sum_{u\in U}\sum_{d\ge1}|a(u)|(du)^{-\sigma}\sup_{y>0}\left(y^\sigma\sum_{l\ge1}l^re^{-yl}\right)=O_{B,r}(\varepsilon).
\]
Finally, for any bounded sequence $b_l$ of mean $M$,
\[
 y^\sigma\sum_{l\geq1}b_l l^r e^{-yl}\longrightarrow r!M\qquad(y\to0^+).
\]
This follows by partial summation from $\sum_{l\leq X}b_l=MX+o(X)$, on substituting $t=yX$ in the resulting integral. Dominated convergence now gives \eqref{eq:limit}.

It suffices to show that $L(\theta)\ne0$ on a dense set modulo $1$ if $B\notin E$. At every such point with $\theta\notin\ZZ$, $D$ is unbounded radially; since $1-e(\theta)\ne0$, the original series is also unbounded radially, precluding its continuation.

\subsection{Rational jumps}

Suppose $B\notin E$ and all jumps are rational. For each reduced denominator $q$ occurring, let $W_q$ be the $q$-periodic function given by $W_q(b)=a_{b/q}$ for $1\leq b\leq q$ coprime to $q$, and zero off the units. Put $g_q=W_q*\mu$. Writing each translate as $u=(kq+b)/q$ and grouping in \eqref{eq:limit} according to $c=d(kq+b)$ gives
\[
 L(\theta)=\sum_q q^\sigma\sum_{c\geq1}\frac{g_q(c)}{c^\sigma}M(c/q,\theta).
\]
If $W_q$ is constant on the units, then $W_q(b)=C\sum_{d\mid (b,q)}\mu(d)$ for some $C$, so $g_q(c)=C\mu(c)$ for $c\mid q$ and is zero otherwise. Let $Q$ be the largest $q$ for which $W_q$ is nonconstant on the units; necessarily $Q\geq3$, since $\varphi(1)=\varphi(2)=1$.

We use roots of prime order to isolate the contribution of $Q$. Take a prime $p$ larger than all the denominators and $\eta=e(k/p)$, $1\leq k<p$. Reducing $c/q=C/s$ with $s\mid q$ and $(C,s)=1$, the rational-mean criterion of Section~\ref{subsec:radial} requires $e(Ck/p)=1$, hence $p\mid C$ and therefore $p\mid c$; thus only $c=pm$ contribute. In particular all terms with $q>Q$ vanish, since $g_q$ is then supported on divisors of $q$. Since
\[
 \ceil{pml/q}=p\floor{ml/q}+\ceil{p\{ml/q\}},
\]
and $\eta^p=1$, the first term does not contribute to $\eta^{\ceil{pml/q}}$. The summand is $q$-periodic in $l$. As $l$ runs modulo $q$, the numbers $\{ml/q\}$ run uniformly over the fractions $b/s$ with $0\leq b<s$, where $s=q/(q,m)$. Hence
\begin{equation}\label{eq:sparse}
 p^\sigma L(k/p)=\sum_{q\leq Q}q^\sigma\sum_{m\geq1}\frac{g_q(pm)}{m^\sigma}
 \frac1s\sum_{b=0}^{s-1}\eta^{\ceil{pb/s}}.
\end{equation}
On grouping terms by the fraction $b/s$, we see that $1/Q$ occurs only for $q=Q$ and $(m,Q)=1$. Its coefficient is
\begin{equation}\label{eq:coef}
 Q^{\sigma-1}\sum_{(m,Q)=1}\frac{g_Q(pm)}{m^\sigma}
 =Q^{\sigma-1}\prod_{\ell\nmid pQ}(1-\ell^{-\sigma})\bigl(W^*(p)-W^*(1)\bigr),
\end{equation}
where the product is over primes and $W^*(a)=\sum_{m\geq1}W_Q(am)m^{-\sigma}$ for $a\geq1$ integral. Indeed, separating the divisors divisible by $p$ gives
\[
 g_Q(pm)=\sum_{\substack{d\mid m\\p\nmid d}}\mu(d)\bigl(W_Q(pm/d)-W_Q(m/d)\bigr).
\]
Substituting $m=dh$ in the sum in \eqref{eq:coef} separates the two absolutely convergent Dirichlet series and gives the Euler product.

The function $W^*$ is nonconstant on the units modulo $Q$, since M\"obius inversion gives $W_Q(a)=\sum_{m\geq1}\mu(m)W^*(am)m^{-\sigma}$. Here $W^*(am)=0$ if $(m,Q)>1$. After fixing a unit class modulo $Q$ on which $W^*$ differs from $W^*(1)$, Dirichlet's theorem supplies arbitrarily large primes $p$ in that class; the Euler product in \eqref{eq:coef} is positive, so \eqref{eq:coef} is then nonzero. For every sufficiently large prime in this class, \eqref{eq:sparse} is a linear combination, with coefficients independent of $k$, of the $k$th powers of
\[
 e(\ceil{pv}/p),\qquad v=b/s,\quad 0\leq b<s\leq Q,
\]
with repeated fractions removed. For large $p$ these numbers are distinct, since they tend to the distinct $e(v)$. Let $N$ be the number of reduced fractions $v=b/s$ with $0\leq b<s\leq Q$, which is independent of $p$. After removing repeated fractions and zero coefficients, the combination involves at most $N$ distinct exponentials. It cannot vanish at $N$ consecutive values of $k$: otherwise the Vandermonde determinant applied to its nonzero terms would force all coefficients to vanish, contradicting the nonvanishing of the coefficient of $1/Q$. Since $N$ is independent of $p$, every fixed open subinterval of $(0,1)$ contains $N$ consecutive fractions $k/p$ for all sufficiently large $p$. This proves density.

\subsection{Irrational jumps}

Suppose some $u\in U$ is irrational. Among the elements of $U$ that are positive rational multiples of $u$, choose the largest, $u_0$. Each progression in $U$ contains at most one such multiple, since the difference of two distinct elements of the same progression is a nonzero integer. Thus the maximum exists. In particular $u_0$ is irrational. Set $x=1/u_0$. We evaluate \eqref{eq:limit} at $\theta=\lambda x$ for positive rational $\lambda$.

By \eqref{eq:mean}, only those $u$ for which
\begin{equation}\label{eq:res}
 ux=A_u+H_u u,\qquad A_u,H_u\in\QQ,
\end{equation}
can contribute. Such $u$ are irrational, so the coefficients are unique. Moreover $A_u\ne0$, since $x$ is irrational. The conditions in \eqref{eq:mean} for $v=du$ are precisely $j=\lambda H_u\in\ZZ$ and $d\lambda A_u\in\ZZ$. In this case the integral equals $(e(\lambda x)-1)u/(2\pi i\lambda A_u)$. Write $\den(y)$ for the positive reduced denominator of a rational number $y$, and put
\[
 K_\sigma(b)=\zeta(\sigma)\sum_{\substack{d\geq1\\ b\mid d}}\frac{\mu(d)}{d^\sigma}
 =\mu(b)\prod_{\ell\mid b}\frac1{\ell^\sigma-1},
\]
where again $\ell$ runs over primes. Thus
\begin{equation}\label{eq:S}
 \frac{2\pi i\lambda\zeta(\sigma)}{e(\lambda x)-1}L(\lambda x)
 =\sum_{\lambda H_u\in\ZZ}\frac{a(u)}{u^r A_u}K_\sigma(\den(\lambda A_u)),
\end{equation}
the sum being restricted to \eqref{eq:res}.

When $H_u=0$, $u$ is a rational multiple of $u_0$. The squarefree support of $\mu$ in \eqref{eq:S} allows us to isolate $u_0$ among these terms. The remaining terms can be infinite in number only when $x$ is quadratic.

We establish two estimates for the terms satisfying \eqref{eq:res}. First,
\[
 \sum_u\frac{|a(u)|}{u^r|A_u|}<\infty.
\]
Secondly, for every sufficiently large prime $p$, the denominators of $A_u$ and $H_u$ are prime to $p$ for every such $u$, and
\begin{equation}\label{eq:unit}
 H_u\equiv0\pmod p\quad\Longrightarrow\quad A_u\not\equiv0\pmod p.
\end{equation}
Here congruences of rational numbers modulo $p$ are taken by inverting their denominators modulo $p$.

Both assertions are immediate on the finitely many progressions meeting \eqref{eq:res} at most once. Suppose that two points $u_1,u_2$ of one progression satisfy \eqref{eq:res}. Relabel them so that $u_2=u_1+m$ with $m\in\ZZ_{>0}$. Writing $u_ix=A_i+H_iu_i$, subtraction gives
\[
 m x=(A_2-A_1)+H_2m+(H_2-H_1)u_1.
\]
Since $x$ is irrational, $H_2\ne H_1$, so $u_1$ is a nonconstant rational affine function of $x$. Consequently the progression has the form $u=k+c+bx$ with $b,c\in\QQ$, $b\ne0$. Substitution into \eqref{eq:res} gives a quadratic equation over $\QQ$ for $x$. Since $x$ is irrational and $b\ne0$, its minimal polynomial has degree $2$, so $x^2=Tx-D_0$ for unique $T,D_0\in\QQ$; moreover $D_0\ne0$, since $D_0=0$ would make $x=T$ rational. Substituting this relation into \eqref{eq:res} and comparing the coefficients of $1$ and $x$ gives
\[
 H_u=(k+c)/b+T,\qquad A_u=-bD_0-(k+c)H_u.
\]
Hence $|A_u|\asymp k^2$ as $k\to\infty$. Since $a(u)$ is bounded and $u\sim k$, the contribution to $\sum_u|a(u)|/(u^r|A_u|)$ from this progression converges.

The denominators of $A_u$ and $H_u$ divide a fixed integer on this progression, by the displayed formulas. Furthermore, if $H_u\equiv0\pmod p$, then
\[
 A_u=-bD_0-(k+c)H_u\equiv -bD_0\pmod p,
\]
which is nonzero after excluding the finitely many primes dividing the fixed numerators or denominators of $b,c,T,D_0$. This proves \eqref{eq:unit}, as there are only finitely many progressions.

For $H_u=0$ we have $A_u=u/u_0\leq1$, with equality only at $u_0$. Let $P$ be the product of the distinct primes dividing the denominators of these finitely many $A_u$, allowing $P=1$. Take
\[
 \lambda=\frac h{Pp},\qquad h\in\ZZ_{>0},\quad h\equiv1\pmod{Pp},
\]
with $p$ a sufficiently large prime not dividing $P$. For $H_u=0$ and $u\ne u_0$, write $A_u=b_u/c_u$ in lowest terms, with $0<b_u<c_u$. If $\ell$ is a prime dividing $c_u$, then $\ell\mid P$ and $\ell\nmid hb_u$, so $\ell^2\mid\den(\lambda A_u)$; since $K_\sigma(b)=0$ whenever $b$ is not squarefree, all such terms vanish. Thus only $u_0$ survives among these terms, contributing $a(u_0)K_\sigma(P)K_\sigma(p)/u_0^r$.

For every contributing term with $H_u\ne0$, the condition $\lambda H_u\in\ZZ$ implies $H_u\equiv0\pmod p$, so \eqref{eq:unit} gives $p\mid\den(\lambda A_u)$. Consequently $|K_\sigma(\den(\lambda A_u))|\leq |K_\sigma(p)|$: if the denominator is not squarefree then $K_\sigma$ vanishes, while otherwise its defining product contains the factor $(p^\sigma-1)^{-1}$ and all remaining factors are at most $1$. After division by $K_\sigma(p)$, the total error is bounded by
\[
 \sum_{\substack{H_u\ne0\\ H_u\equiv0\bmod p}}\frac{|a(u)|}{u^r|A_u|}=o(1),
\]
by dominated convergence, using the summability estimate above, since each fixed nonzero $H_u$ is excluded modulo all sufficiently large $p$. This bound is independent of $h$. Taking $p$ sufficiently large so that the normalised error is less than $|a(u_0)K_\sigma(P)|/(2u_0^r)$ gives $L(hx/(Pp))\ne0$ for every $h\equiv1\pmod{Pp}$, $h>0$. These frequencies are $x/(Pp)+kx$ with $k\geq0$, hence dense modulo $1$ by Kronecker's theorem, since $x$ is irrational. This proves Theorem~\ref{thm:B}.

\section{Proof of Theorem~\ref{thm:one}}\label{sec:one}

Retain the notation of Section~\ref{sec:floor}. In particular $g=f*1$ is multiplicative. Whenever $F_{B_q,f}$ is polynomial, denote its polynomial extension by $T_q(X)$ and put $R_q(X)=T_q(X)-T_q(X-1)$. The value $T_q(0)$ need not agree with the empty sum. Taking differences in \eqref{eq:dilate} gives
\begin{equation}\label{eq:block}
 \sum_{j=0}^{q-1}g(qn-j)=qg(n)+R_q(n)\qquad(n\geq2).
\end{equation}
Write $R=R_2$, $a_i=g(2^i)$ and $c_i=2a_i-a_{i+1}$ for $i\geq0$. For $q=2$, \eqref{eq:block} expresses $g(2x-1)$ in terms of $g(x)$ and $g(2x)$. Factoring out the powers of two in these last two terms gives, for $x\geq2$,
\begin{equation}\label{eq:odd}
 g(2x-1)=R(x)+c_i g(m)\qquad(x=2^i m\geq2,\ m\ \text{odd}).
\end{equation}

Suppose that $T_2(n)=P_r(2n)-2P_r(n)$. At $n=1$ we get $g(2)=2^r$. Hence, with $c=c_0=2-2^r$,
\[
 R(X)=(2X-1)^r-cX^r.
\]
We first show that $g(m)=m^r$ on the progression $m\equiv1\pmod M$, where $M=4$ for $r=1$ and $M=6$ for $r\geq2$. For $r=1$ this follows immediately from \eqref{eq:odd} with odd $x\ge3$, together with $g(1)=1$, since $c=0$.

Let $r\geq2$ and $m\equiv1\pmod6$. Put $x=4m$ and $b=g(3)$. As $3\nmid 2x-1$, we can compute $g(6x-3)$ in two ways. Applying \eqref{eq:odd} at $x$, $3x-1$ and $3x/2$, we get
\[
 \begin{aligned}
 b\bigl(R(x)+c_2g(m)\bigr)&=g(6x-3)=R(3x-1)+cg(3x-1)\\
 &=R(3x-1)+c\bigl(R(3x/2)+c_1 b g(m)\bigr).
 \end{aligned}
\]
Put
\[
 \begin{aligned}
 P(X)&=bR(X)-R(3X-1)-cR(3X/2)\\
 &=(b-3^r)(2X-1)^r+c\bigl(c(3/2)^r-b\bigr)X^r.
 \end{aligned}
\]
This polynomial is nonzero: if the constant term vanishes, then $b=3^r$, and the coefficient of $X^r$ is nonzero since $c<0$. The displayed identity is $P(4m)=b(cc_1-c_2)g(m)$. Thus the coefficient $b(cc_1-c_2)$ cannot vanish: otherwise $P(4m)=0$ for all $m\equiv1\pmod6$, contradicting $P\ne0$. Hence $g(m)$ agrees with a polynomial $A(m)$ on this progression.

Fix $u>1$ with $u\equiv1\pmod6$. By multiplicativity, $A(um)=A(u)A(m)$ for infinitely many $m\equiv1\pmod6$ coprime to $u$, and hence $A(uX)=A(u)A(X)$ identically. If two distinct powers $X^i$ and $X^j$ occurred with nonzero coefficients, we would have $u^i=A(u)=u^j$, impossible. Since $A(1)=1$, there is at least one nonzero coefficient, and hence $A(X)=X^k$ for some integer $k\geq0$. Since $2m-1\equiv1\pmod6$ for every $m\equiv1\pmod6$, \eqref{eq:odd} for all sufficiently large such $m$ gives
\[
 (2m-1)^k-cm^k=(2m-1)^r-cm^r.
\]
For $d\ge1$ the coefficient $2^d-c$ is nonzero because $c<0$, so $(2m-1)^d-cm^d$ has degree $d$. Thus equality of the two polynomials forces $k=r$, while $k=0$ is impossible by degree since $r\ge2$.

For either value of $M$, the ratio $g(y)/y^r$ is constant, say $\eta$, on $y\equiv-1\pmod M$. Indeed, given two positive such integers, choose a positive third in the same class and coprime to both; such an integer exists because the progression $y\equiv-1\pmod M$ contains integers avoiding the finitely many prime divisors of the product of the two. Each product with the third integer is $1$ modulo $M$, so the two ratios are equal. Now take $m\equiv1\pmod M$ and $x=Mm/2$ in \eqref{eq:odd}. This gives
\[
 \eta(Mm-1)^r=(Mm-1)^r+
 \begin{cases}
 c_1m^r,&M=4,\\
 c(b-3^r)m^r,&M=6.
 \end{cases}
\]
Comparing constant terms gives $\eta=1$. For $M=4$ this settles all odd arguments. For $M=6$, taking $x=3^j$ in \eqref{eq:odd} gives $c(g(3^j)-3^{jr})=0$ for $j\geq1$, since $2\cdot3^j-1\equiv-1\pmod6$. As $c\ne0$, multiplicativity again settles all odd arguments.

Since $g(2n-1)=(2n-1)^r$ for every $n\geq1$, \eqref{eq:block} gives $g(2n)=2g(n)-cn^r$ for $n\geq2$, and the same holds at $n=1$. Thus $g(n)=n^r$ for every $n$, whence $f=J_r$ by M\"obius inversion. The converse is \eqref{eq:tests}.

\section{Proof of Theorem~\ref{thm:f}}

It remains to prove \textup{(ii)}$\Rightarrow$\textup{(iii)}; we shall show that either $g(n)=n^k$ for some $k\geq0$ or $g=J_0$. We keep the notation of Section~\ref{sec:one} and put $a=g(2)$, $b=g(3)$. Suppose that $T_2$ and $T_3$ are polynomials. Then so is $T_4$, since
\begin{equation}\label{eq:commute}
 T_4(X)=T_2(2X)+2T_2(X),\qquad T_2(3X)+2T_3(X)=T_3(2X)+3T_2(X)
\end{equation}
by \eqref{eq:dilation}.

We shall compare the blocks of lengths $2,3,4$ in \eqref{eq:block}.

\subsection{Integers prime to six}

Suppose first that $g$ agrees with a polynomial $A$ on the integers coprime to $6$. For every $u>1$ coprime to $6$, multiplicativity gives $A(um)=A(u)A(m)$ for infinitely many $m\equiv1\pmod6$ coprime to $u$, hence $A(uX)=A(u)A(X)$; the coefficient comparison in Section~\ref{sec:one} therefore gives $A(X)=X^k$ and $g(n)=n^k$ for $(n,6)=1$, with $k\geq0$. Taking $x\equiv1\pmod6$ in \eqref{eq:odd} gives
\begin{equation}\label{eq:R2}
 R(X)=(2X-1)^k+(a-2)X^k.
\end{equation}
Consequently $g(2x-1)=(2x-1)^k$ for every odd $x$ coprime to $6$ (including $x=1$ since $g(1)=1$). For any $j\geq1$ choose $m=1$ or $7$ so that $3^j m\equiv1\pmod4$. Then $x=(3^j m+1)/2$ is coprime to $6$, so $g(3^j)m^k=(3^j m)^k$. Hence $g(n)=n^k$ for all odd $n$.

For odd $n>1$, \eqref{eq:block} gives
\[
 g(3n-1)=R_3(n)+3n^k-(3n)^k-(3n-2)^k.
\]
Thus $g(y)$ is a fixed polynomial in $y$ for $y\equiv2\pmod6$, $y>2$ (here $g(3n)=(3n)^k$ and $g(3n-2)=(3n-2)^k$ because $3n$ and $3n-2$ are odd). For each $i\geq1$ there are infinitely many such $y=2^i m$ with $m$ odd, by choosing $m$ odd and $2^{i-1}m\equiv1\pmod3$. On these arguments the polynomial equals $a_i(y/2^i)^k$. Hence $a_i/2^{ik}$ is independent of $i\geq1$. In particular $a_2=2^ka$, and \eqref{eq:block} at $q=n=2$ together with \eqref{eq:R2} gives
\[
 2^ka+3^k=2a+3^k+(a-2)2^k.
\]
Thus $a=2^k$ and $g(n)=n^k$ everywhere.

\subsection{Comparing consecutive blocks}

Suppose now that $g$ does not agree with a polynomial on the integers coprime to $6$.

For $j=2,3$ put
\[
 U_j(X)=R_{j+1}(X/(j+1))-R_j(X/j).
\]
Take $X=2^i3^s n$ with $(n,6)=1$, $i\geq2$ and $s\geq1$ for $j=2$, $s\geq2$ for $j=3$. Subtract the blocks of lengths $j+1$ and $j$ ending at $X$. Since $X/j$ is even and divisible by $j$, we have $\gcd(j,X/j-1)=1$ (for $j=2$ this follows from $i\ge2$, and for $j=3$ from $s\ge2$), so $g(X-j)=g(j)g(X/j-1)$. Thus
\begin{align*}
 g(X-j)&=U_j(X)+(j+1)g(X/(j+1))-jg(X/j)\\
 &=g(j)\bigl(R(X/(2j))+2g(X/(2j))-g(X/j)\bigr).
\end{align*}
For fixed $i,s$, the two sides have the form $P_1(n)+C_1g(n)=P_2(n)+C_2g(n)$ for every $n$ coprime to $6$, where $P_1,P_2$ are polynomials in $n$ and $C_1,C_2$ are constants. If $C_1\ne C_2$, this expresses $g(n)$ as a polynomial in $n$ on all integers coprime to $6$; hence $C_1=C_2$, and then $P_1=P_2$ as polynomials. The polynomial parts therefore agree, and we obtain
\begin{equation}\label{eq:U}
 U_2(X)=aR(X/4),\qquad U_3(X)=bR(X/6).
\end{equation}
Writing $b_s=g(3^s)$, the remaining terms give, respectively,
\begin{align}
 3a_i b_{s-1}&=\bigl((2-a)a_{i-1}+2aa_{i-2}\bigr)b_s &&(i\geq2,\ s\geq1),\label{eq:aa}\\
 (b-3)a_i b_{s-1}&=2b a_{i-1}b_{s-1}-4a_{i-2}b_s &&(i\geq2,\ s\geq2).\label{eq:bb}
\end{align}

Taking differences in \eqref{eq:commute} gives $R_4(Y)=R(2Y)+R(2Y-1)+2R(Y)$, so
\[
 U_2(X)+U_3(X)=R(X/2-1)+2R(X/4).
\]
Substituting \eqref{eq:U} and replacing $X$ by $6X$ gives
\begin{equation}\label{eq:scale}
 R(3X-1)+(2-a)R(3X/2)=bR(X).
\end{equation}

We first treat $ab\ne0$. Put $D_i=(2-a)a_{i-1}+2aa_{i-2}$. Taking $s=1$ in \eqref{eq:aa} gives $3a_i=bD_i$. Since $D_2=a(4-a)$, if $D_2=0$ then $a_2=0$ and $D_3=2a^2\ne0$; hence at least one of $D_2,D_3$ is nonzero. For such an index $i$, comparing \eqref{eq:aa} at $s=1$ and at general $s$ gives $b_s=bb_{s-1}$, and induction gives $b_s=b^s$. Equation \eqref{eq:bb} then becomes
\[
 (b-3)a_i=2ba_{i-1}-4ba_{i-2}.
\]
Eliminating $a_i$ between this relation and $3a_i=bD_i$, and shifting the index, yields
\[
 C_1a_k+C_2a_{k-1}=0\quad(k\ge1),\qquad
 C_1=-ab+3a+2b-12,\quad C_2=2ab-6a+12.
\]
If $C_1=0$, taking $k=1$ gives $C_2=0$; but $C_2=0$ implies $ab-3a=-6$, hence $C_1=2(b-3)$, and then $C_1=0$ would force $b=3$, whence $C_2=12$, contradicting $C_2=0$. Thus $C_1\ne0$. At $k=1$ we have $C_1a+C_2=0$, so the recurrence gives $a_k=aa_{k-1}$ and hence $a_k=a^k$ for all $k\ge0$. Substituting $a_i=a^i$ and $b_s=b^s$ into \eqref{eq:aa} and \eqref{eq:bb}, dividing \eqref{eq:aa} by $a^{i-1}b^{s-1}$ and \eqref{eq:bb} by $a^{i-2}b^{s-1}$, now gives
\[
 3a=(4-a)b,\qquad (b-3)a^2=2b(a-2).
\]
Since $a,b\ne0$ and $4-a\ne0$ by the first equation, eliminating $b$ yields $(a-1)(a-2)=0$, so $(a,b)=(1,1)$ or $(2,3)$.

For $(a,b)=(1,1)$ comparison of leading coefficients forces $R=0$. For $(a,b)=(2,3)$ we get $R(3X-1)=3R(X)$. Writing $Q(Y)=R(Y+1/2)$ gives $Q(3Y)=3Q(Y)$, so only the linear coefficient of $Q$ can be nonzero. Writing $Q(Y)=\lambda Y$, the value $R(2)=a_2+b-2a=3$ gives $3\lambda/2=3$, hence $\lambda=2$ and $R(X)=2X-1$. Since $a_i=a^i$, induction using \eqref{eq:odd} gives $g(n)=1$ or $g(n)=n$, respectively. Both contradict our assumption on the integers prime to $6$.

\Needspace{5\baselineskip}
\subsection{The case \texorpdfstring{$g(2)g(3)=0$}{g(2)g(3) = 0}}

Suppose finally that $ab=0$. We claim that $R$ is constant. Otherwise let $d=\deg R\geq1$. Then $\deg T_2=\deg T_4=d+1$. Writing $T_q(X)=\sum_m t_{q,m}X^m$, the second identity in \eqref{eq:commute} gives
\[
 (3^m-3)t_{2,m}=(2^m-2)t_{3,m}.
\]
For $m\geq2$ both factors are nonzero, so $\deg T_3=d+1$. By \eqref{eq:commute}, the leading terms of $T_q$ for $q=2,3,4$ are $C(q^{d+1}-q)X^{d+1}$ with the same $C\ne0$. Consequently the leading coefficient of $R_q$ is $(d+1)C(q^{d+1}-q)$, so that of $U_j(X)=R_{j+1}(X/(j+1))-R_j(X/j)$ is
\[
 (d+1)C\bigl(1+j^{1-d}-(j+1)^{1-d}\bigr).
\]
On the other hand, by the polynomial-part identity \eqref{eq:U}, the leading coefficient of $U_j(X)=g(j)R(X/(2j))$ is $g(j)(d+1)C(2-2^{1-d})/j^d$. Equating the two gives
\[
 g(j)=j^d\frac{1+j^{1-d}-(j+1)^{1-d}}{2-2^{1-d}}>0\qquad(j=2,3),
\]
contradicting $ab=0$.

Write $R=t$. Since $b_0=g(3^0)=1$, equation \eqref{eq:aa} with $s=1$ reads $3a_i=b((2-a)a_{i-1}+2aa_{i-2})$. If $b=0$, this gives $a_i=0$ for every $i\geq2$; if $a=0$, then $a_1=0$ and induction in $3a_i=2ba_{i-1}$ gives the same conclusion. Since $ab=0$, one of these cases holds. Thus $t=b-2a$ by the block of length two at $n=2$. By \eqref{eq:U} and \eqref{eq:scale},
\[
 R_3=(1+a)t,\qquad (3-a-b)t=0.
\]
Since $T_2(1)=a-1$, $T_3(1)=a+b-2$ and $T_3(0)=2T_2(0)$ by \eqref{eq:commute}, and since $R_2(1)=t$ and $R_3(1)=(1+a)t$, we get $b-a=(a-1)t$.

If $t\ne0$, equation \eqref{eq:scale} gives $a+b=3$, and together with $ab=0$ this gives $(a,b)=(3,0)$ or $(0,3)$. Then $t=b-2a$ gives $t=-6$ or $3$, whereas $b-a=(a-1)t$ gives $t=-3/2$ or $-3$, a contradiction in either case. Hence $t=a=b=0$.

Since $a_0=1$ and $a_i=0$ for $i\geq1$, we have $c_0=2$ and $c_i=0$ for $i\ge1$. Also $g(3)=b=0$. For odd $N=2x-1\geq5$, \eqref{eq:odd} gives $g(N)=0$ if $x$ is even and $g(N)=2g(x)$ if $x$ is odd. Since $x<N$, strong induction gives $g(N)=0$ for every odd $N>1$. Even arguments vanish by multiplicativity.

Hence either $g=\id_k$ for some $k\geq0$ or $g=J_0$. M\"obius inversion gives $f=J_k$ or $f=\mu$, respectively, completing the proof of Theorem~\ref{thm:f}.

\subsection*{AI disclosure}
Large language models were used to assist in checking the arguments presented and to tighten the exposition. The author takes full responsibility for the mathematical content of the paper.

\bibliographystyle{plain}
\bibliography{references}
\end{document}